\documentclass[11pt,a4paper]{amsproc}
\usepackage[T1]{fontenc}
\usepackage{amsmath,amssymb,amsthm,comment}
\usepackage[margin=1.3in]{geometry}
\usepackage[hidelinks]{hyperref}
\newtheorem{theorem}{Theorem}
\newtheorem{lemma}[theorem]{Lemma}
\newtheorem{up}[theorem]{Proposition}

\theoremstyle{definition}
\newtheorem{definition}[theorem]{Definition}
\theoremstyle{remark}

\newcommand{\diam}{\operatorname{diam}}
\newcommand{\N}{\mathbb N}
\newcommand{\Z}{\mathbb Z}
\newcommand{\C}{\mathcal C}
\newcommand{\F}{\mathcal F}
\newcommand{\E}{\mathcal E}

\newcommand{\htop}{\mathsf{h}_{\mathrm{top}}}
\title[Independence and non-Suslinian continua]{Independence sets and non-Suslinian continua}
\author[D.S. Lipham]{David Sumner Lipham}
\subjclass[2020]{37B40, 37B45, 54F15}

\begin{document}

\begin{abstract}
We show that each nondegenerate metric continuum admitting a positive entropy or weakly mixing homeomorphism is non-Suslinian. This resolves the Seidler--Kato conjecture.
\end{abstract}
\maketitle

\

\section{Introduction and main result}

A continuum is a  compact connected metric space. A continuum $X$ is \textit{Suslinian} if every pairwise disjoint family of nondegenerate subcontinua of $X$ is countable.  Throughout, $h:X\to X$ is a homeomorphism, and $\htop(h)$ denotes its \textit{topological entropy}. We say that $h$ is \textit{weakly mixing} if $h\times h$ is topologically transitive. 

 \smallskip

Examples of continua which admit  positive entropy and weakly mixing homeomorphisms include  spheres,  torii, solenoids,  Plykin attractors \cite{ply}, the  bucket-handle continuum (Smale horseshoe) \cite{Barge1986}, the pseudo-arc \cite{MT1991,KO2010,BCO2026}, the pseudo-circle \cite{BO2015,BO2023},   Cantor and Lelek fans \cite{BEK2023,B2025,O2025}, and the  Sierpiński carpet \cite{BNW2007,BO2018}. All of these examples are  known to be non-Suslinian. The goal of this paper is to prove:

\begin{theorem}\label{thm:main}
Let $X$ be a nondegenerate metric continuum. If $X$ admits a homeomorphism $h$ such that 
\begin{enumerate}
\item $\htop(h)>0$, or
\item $h$ is topologically weakly mixing,
\end{enumerate}
then $X$ is non-Suslinian. More precisely, there exist $\varepsilon>0$ and a Cantor family of pairwise disjoint subcontinua of $X$, each of diameter at least $\varepsilon$.
\end{theorem}

Case 1 of the theorem resolves Seidler's conjecture from  1990, and  answers a  question of Kato from 1993. Seidler \cite{Seidler1990} proved that all homeomorphisms of regular continua have zero topological entropy and conjectured that the same conclusion holds for rational continua.  Around the same time, Kato \cite{kat,Kato1993} proved that each continuum admitting an expansive homeomorphism is non-Suslinian, and asked whether the same is true of every continuum admitting a positive entropy homeomorphism.  Theorem 1 answers Kato's question positively and proves Seidler's conjecture, since every rational continuum is Suslinian. Mouron \cite{Mouron} announced a positive answer to Kato's question  in 2016, but  the proof in  \cite{Mouron}  relies on a false topological lemma; see \cite{Lipham2019}.

  \smallskip

 Case 2 of the theorem was of independent interest to the author, particularly in the planar setting. It was also partially motivated by a  question of Kato from \cite{Kato1993}: \textit{If $X$ is a continuum which admits a homeomorphism with sensitive dependence on initial conditions, then is $X$ non-Suslinian?} Sensitive dependence is implied by weak mixing. A  negative answer to this question was established  in \cite{MaiShi2007}.

  \smallskip

Partial results  were   obtained recently by Daghar \cite{d1,d2}.  In \cite{d1} he proved that a homeomorphism of a  hereditarily locally connected continuum must have zero topological entropy, if it has a periodic point. And together,  \cite{d1} and \cite{d2} establish that finitely Suslinian continua do not admit weak mixing homeomorphisms. Moreover, the simple closed curve is the only finitely Suslinian continuum that admits a transitive homeomorphism (which must be conjugate to an irrational rotation of the circle).

\subsection*{Summary of the proof}The alternative hypotheses in Theorem 1 will be handled simultaneously through a common independence property. Although neither implies the other, positive entropy and weak mixing are in fact similarly characterized by  independence sets. By Kerr and Li \cite{KerrLi}, $\htop(h)>0$ is equivalent to the existence of a pair of disjoint neighborhoods in $X$ which admit an independence set of positive upper density, and weak mixing is equivalent to the assertion that every two neighborhoods in $X$ admit an infinite independence set.

 \smallskip
 
The proof  of Theorem 1 may  be understood vaguely as follows. 
Given a continuum $X$ and a homeomorphism $h:X\to X$ that has positive entropy or is weakly  mixing, we find disjoint  neighborhoods $V_0,V_1$  and finite independence sets $F_N$   which grow exponentially by disjoint translates. Each linked family of subcontinua of $X$ produces a binary sequence  which tracks when its  elements avoid containment in $V_0$ or $V_1$.  Given linked families $\mathcal F_k$ and associated sequences $b_k$, the independence sets $F_N$  admit binary labelings $s_N$ which nearly agree with $b_k$ for every $k\leq N$. Then by independence we can find continua $A_N$ prescribed by $s_N$, which  eventually  do not belong to a given  $\mathcal F_k$, since they are contained in a forbidden $V_i$. Moreover, this is arranged so that each $A_N$ has diameter greater than some fixed $\varepsilon>0$, and no Hausdorff limit of the sequence $A_N$ belongs to any  $\mathcal F_k$.   Suslinian continua are covered by countably-many linked families at small scales, hence the argument shows that $X$ is not Suslinian.

\subsection*{Outline of the paper}
\begin{itemize}
\item The topological lemma on linked families and the Suslinian property is proved  in Section 2. 

\item Results of Sections 3 and 4 establish a sequence of independence sets for $V_0,V_1$ which recursively double in size by translation. 

\item Labelings of the independence sets that are consistent with  given  binary sequences are shown to exist   in Section 5.

\item The preceding elements are combined in Section 6 to prove Theorem 1,  along the lines of the summary above.
\end{itemize}

\subsection*{Acknowledgments} OpenAI's GPT-6 was used to prove Theorem 1. It arrived at a solution after solving several easier but related problems, and building on  those results as prompted by the author. The proof presented in this work tracks closely with model responses, although details and exposition  were added/edited for clarity and context. The author has checked every component of the argument and attests to the mathematical correctness of the proof.

\section{Linked families and the Suslinian property}

\begin{definition}For $\varepsilon>0$, let
\[
 \C_\varepsilon(X)=\{C\subset X:C\text{ is a subcontinuum and }\diam C\geq\varepsilon\}.
\]
\end{definition}
The hyperspace $\mathcal C (X)$ consisting of all subcontinua of $X$ is known to be a 
compact metric space in the Hausdorff metric $d_H$. Note that $\mathcal C_\varepsilon (X)$ is a closed subset of $\mathcal C(X)$, hence it is compact. 

\begin{definition}A family of continua $\F\subset\C_\varepsilon(X)$ is  \textbf{linked} if $C\cap D\ne\varnothing$ for every $C,D\in\F$. A family  $\mathcal G\subset \mathcal C_{\varepsilon}(X)$ is \textbf{$\sigma$-linked} if  $\mathcal G$ is a countable union of linked families. Note that the properties of being linked or $\sigma$-linked are hereditary for subsets.\end{definition}

\begin{lemma}\label{lem:cover}
If $X$ is Suslinian, then $\C_\varepsilon(X)$ is $\sigma$-linked for every $\varepsilon>0$. Moreover, if $\C_\varepsilon(X)$ is not $\sigma$-linked then it contains a Cantor set of pairwise disjoint continua. 
\end{lemma}
\begin{proof}Let $\mathcal Z=\mathcal C_{\varepsilon}(X)$.  Let $\mathcal W$ be the union of all open $\sigma$-linked subsets of $\mathcal Z$. We observe that $\mathcal W$ is itself $\sigma$-linked by second countability of $\mathcal Z$. Indeed, let $\mathcal U_n$ be a countable basis for $\mathcal Z$. For each $C\in \mathcal W$ there exists an open $\sigma$-linked constituent $\mathcal W'$ of $\mathcal W$ and $n(C)$ such that $C\in \mathcal U_{n(C)}\subset \mathcal W'$.  Note that each $\mathcal U_{n(C)}$ is $\sigma$-linked, and that  $$\mathcal W=\bigcup_{C\in \mathcal W}  \mathcal U_{n(C)}$$ is a countable union. Therefore  $\mathcal W$ is $\sigma$-linked.

Suppose that $\mathcal Z$ is not $\sigma$-linked. Then $\mathcal K=\mathcal Z\setminus \mathcal W$ is nonempty and compact. No nonempty relatively open subset of $\mathcal K$ is linked. Indeed, if $\mathcal V\subset \mathcal Z$ is open, $\mathcal V\cap \mathcal K\ne\varnothing$, and $\mathcal V\cap \mathcal K$ is linked, then $\mathcal V=(\mathcal  V\cap \mathcal  K)\cup(\mathcal  V\cap \mathcal  W)$ is $\sigma$-linked, which contradicts maximality of $\mathcal W$. Thus every nonempty relatively open subset $\mathcal V$ of $\mathcal K$ contains two  disjoint elements of $\mathcal C_{\varepsilon}(X)$. Moreover  there are nonempty relatively open sets $\mathcal V'_0,\mathcal V'_1\subset \mathcal V$ which have disjoint closures and satisfy that every member of $\overline{\mathcal V'_0}$ is disjoint from every member of $\overline{\mathcal V'_1}$. By a standard recursive argument this produces a Cantor set of pairwise disjoint members of $\mathcal C_{\varepsilon}(X)$.\end{proof}

\section{Independence sets and positive upper density}
 An excellent reference for  topological entropy and weak mixing is \cite{zz}, which contains the basic definitions and equivalent formulations. We will not require the precise definition of $\htop(h)$ that was applied in  \cite{Seidler1990}.  We only need the following characterization by Kerr and Li.

\begin{up}[{\cite[Proposition 3.9(2)]{KerrLi}}]\label{pkl}Let $X$ be a compact metric space and $f:X\to X$ be continuous. $\htop(f)>0$ iff there exist nonempty open sets \(V_0,V_1\subset X\) with disjoint closures admitting an independence set of positive upper density.\end{up}

\begin{definition}Let $h:X\to X$ be a homeomorphism. A set  $F\subset\Z$ is an \textbf{independence set} for a pair subsets $(V_0,V_1)$ of $X$ if for every nonempty finite $J\subset F$ and every labeling $s:J\to\{0,1\}$,
\[
 \bigcap_{t\in J}h^{-t}[V_{s(t)}]\ne\varnothing.
\] 
\end{definition}

Observe that translation preserves independence.

\begin{definition}For a set $I\subset\mathbb Z$, the \textbf{upper density}
of $I$ is defined by
\[
    \overline{d}(I)
    =\limsup_{n\to\infty}
    \frac{|I\cap\{1,\ldots,n\}|}{n}.
\]
We say that $I$ has \textbf{positive upper density} if
$\overline{d}(I)>0$.\end{definition}

We will also use the following elementary fact.

\begin{up}\label{l8} If $A\subset\Z$ has positive upper density, then for arbitrarily large positive integers $q$, the set $A\cap(A-q)$ has positive upper density. \end{up}

\section{Doubling of independence sets via translation}

\begin{lemma}\label{lem:ind}
Under either hypothesis of Theorem~\ref{thm:main}, there exist nonempty open sets $V_0,V_1$ with disjoint closures, finite independence sets $F_k\subset\Z$ for $(V_0,V_1)$,   and integers $q_k$ satisfying
\begin{equation}\label{eq:hierarchy}
 |F_k|=2^{k+2},\qquad F_{k+1}=F_k\cup(F_k+q_k), \qquad q_k>\diam F_k.
\end{equation}
\end{lemma}
\begin{proof}[Proof for weak mixing $h$] Choose any nonempty open sets $V_0,V_1$ having disjoint closures. Begin with the independence set $F=\{0\}$. Given a finite independence set $F$, for each labeling $s:F\to\{0,1\}$ put
\[
 W_s=\bigcap_{t\in F}h^{-t}[V_{s(t)}].
\]
Each $W_s$ is nonempty and open. 

Weak mixing implies transitivity of every finite Cartesian power of $h$ by  Furstenberg's theorem. Consequently there exists $q>\diam F$ such that 
\begin{equation}
 W_s\cap h^{-q}[W_u]\ne\varnothing
\end{equation}
 for every ordered pair of labelings $(s,u)$. To see this, enumerate all binary labelings of $F$ as $s_i$ with  $1\leq i\leq n=2^{|F|}$. Let $H$ be the  Cartesian power of $n^2$ factors of $h$. By transitivity of $H$, there exists $\mathbf x\in \prod_{i=1}^n (W_{s_i})^n$ which has a dense orbit under $H$.  Thus there exists a positive integer $q$ such that $H^{q}(\mathbf x)\in (\prod_{i=1}^n W_{s_i})^n$. This holds for infinitely many $q$ since $X$ has no isolated points, so we may obtain $q>\diam F$. We have $\mathbf x(i,j)\in W_{s_i}\cap h^{-q}[W_{s_j}]$ for all $i,j\leq n$,  which proves  (2).

 Expanding the intersection in (2) gives
\[
 \bigcap_{t\in F}h^{-t}[V_{s(t)}]\;\cap\;
 \bigcap_{t\in F+q}h^{-t}[V_{u(t-q)}]\ne\varnothing,
\]
where a change of index $t\mapsto t+q$ was performed in $h^{-q}[W_u]$. This shows that $F\cup (F+q)$ is an independence set, as every labeling $v$ of $F\cup (F+q)$ can be decomposed into \[
v(t)=
\begin{cases}
s(t), & t\in F,\\
u(t-q), & t\in F+q.
\end{cases}
\] for two labelings $s$ and $u$ of $F$. It has twice the cardinality of $F$, since $F$ and $F+q$ are disjoint. After doubling three times like this, we obtain an independence set $F_1$ with $|F_1|=8$.  Continue recursively to obtain~\eqref{eq:hierarchy} for all $k$.\end{proof}

\begin{proof}[Proof  for positive entropy $h$]  By Proposition \ref{pkl} there exist non-empty open sets $V_0,V_1$ with disjoint closures such that  $(V_0,V_1)$ admits an independence set $I\subset\N$ of positive upper density.  Say that a pair  $\langle A,F\rangle$ of subsets of $\mathbb Z$ is good if $F$ is an independence set,  $A+F\subset I$ and $\overline d(A)>0$.

Put $F=\{0\}$ and $A=I$. Then $\langle A,F\rangle$ is good. Choose $q>\diam F$ such that $A'=A\cap(A-q)$ has positive upper density (Proposition \ref{l8}) and put $F'=F\cup(F+q)$. Then
$
 A'+F'\subset I.$ 
 Combined with the fact that $A'$ is nonempty, this means that a translate of $F'$ is contained in $I$, and therefore $F'$ is an independence set. Hence $\langle A',F'\rangle$ is good and $|F'|=2|F|$. Repeating this process three times produces a good pair $\langle A_1,F_1\rangle$ with $|F_1|=8$. Continue  recursively to obtain ~\eqref{eq:hierarchy} for all $k$.
\end{proof}

\section{Binary labeling of independence sets}

\begin{lemma}\label{lem:label}
Suppose $F_k$ satisfy~\eqref{eq:hierarchy}. Given  any  binary sequences $b_k:\Z\to\{0,1\}$, $k\geq1$, for each $N\geq1$ there exists a labeling $s_N:F_N\to\{0,1\}$ with the  property: 
\begin{align}\label{eq:avoid}
&\text{for every $j\in F_N$ and every $1\leq k\leq N$, there exists $t\in F_N$ such that} \\
&\notag \text{$|t-j|\leq \diam F_k\text{ and }  s_N(t)= b_k(t-j).$}
\end{align}
\end{lemma}
\begin{proof}
Call a labeling of $F_N$  admissible if it satisfies ~\eqref{eq:avoid}. We prove inductively that the number of admissible labelings of $F_N$ is at least $2^{c_N|F_N|}$, where
\[
 c_N=1-\sum_{k=1}^N\frac1{|F_k|}\geq\frac{3}{4}.
\]

For $N=1$ there are $2^8$ labelings of $F_1$ and at most $8$ are inadmissible. Indeed if $s$ is inadmissible then there exists $j\in F_1$ such that $s(t)=1-b_1(t-j)$.   So $2^{8}-8\geq2^{7}=2^{c_1|F_1|}$ admissible labelings remain.

Suppose the assertion holds for $N-1$. By~\eqref{eq:hierarchy}, $F_N$ consists of two disjoint translated copies of $F_{N-1}$. Consider   admissible labelings on the two copies independently. Translation preserves the differences $t-j$, so these combined labelings satisfy ~\eqref{eq:avoid} for every $k<N$. And there are at least
\[
 (2^{c_{N-1}|F_{N-1}|})^2=2^{c_{N-1}|F_N|}
\]
such labelings. We  can obtain ~\eqref{eq:avoid} for $k=N$ by discarding   at most   $|F_N|$ of them, because for each $j\in F_N$ there is  only one binary labeling of $F_N$ differs from $b_N(t-j)$ for every $t\in F_N$.  The number of  labelings that remain  is at least
\begin{align*}
 2^{c_{N-1}|F_N|}-|F_N|
 &\geq 2^{c_{N-1}|F_N|-1}\\
 &=2^{(c_{N-1}-1/|F_N|)|F_N|}=2^{c_N|F_N|}.
\end{align*}
 The inequality holds because $|F_N|\geq 8$ and $c_{N-1}\geq 3/4$. Thus $F_N$ has at least $2^{c_N|F_N|}$ admissible labelings. This completes the induction.\end{proof}

\section{Proof of Theorem~\ref{thm:main}}

\subsection*{Step 1: Binary labelings for linked families} Let $V_0,V_1$ and $F_k$ be given by Lemma~\ref{lem:ind}. 
Let $U_0$ and $U_1$ be open subsets of $X$ such that $\overline{V_i}\subset U_i$ and $\overline U_0\cap \overline U_1 = \varnothing$. 
Let $\varepsilon>0$ such that
\begin{equation}\label{eq:margin}
 d(\overline{V_i},X\setminus U_i)>\varepsilon\qquad (i=0,1).
\end{equation}
We will show that $\C_\varepsilon(X)$ is not $\sigma$-linked. To that end,  for every $k\geq 1$ let $\F_k$ be a linked family of subcontinua of $X$.

Assign to each $\mathcal F_k$ a  binary sequence $b_k$ that is defined as follows. Given $k\geq 1$ and $r\in \mathbb Z$, choose $b_k(r)\in \{0,1\}$ such that:
 \begin{equation}C\in \mathcal F_k \implies h^r[C]\not\subset \overline U_{b_k(r)}.\end{equation} This selection is possible because $\mathcal F_k$ is linked and $\overline U_0\cap \overline U_1=\varnothing$.

  For every $N\geq1$, choose a binary  labeling $s_N:F_N\to \{0,1\}$ which satisfies the conditions of Lemma~\ref{lem:label} for  the  binary sequences $b_k$ $(k\leq N)$.

\subsection* {Step 2: Continua in labeled  intersections} For each $N\geq 1$ define
\[
 H_N=\bigcap_{t\in F_N}h^{-t}[\overline U_{s_N(t)}].
\]
By independence of the set $F_N$, there is a point
\[
 p_N\in\bigcap_{t\in F_N}h^{-t}[V_{s_N(t)}].
\]
Let $C_N$ denote the component of $H_N$ containing $p_N$. 

Since  $H_N$ is a nonempty, proper and closed subset of the continuum $X$, by the boundary bumping theorem \cite[Lemma 6.1.25]{eng}, $C_N$ meets $\partial_X H_N$. Furthermore,
\[
 \partial_X H_N\subset\bigcup_{t\in F_N}h^{-t}[\partial_X \overline U_{s_N(t)}],
\]
 using the fact that  the boundary of any finite intersection of sets is contained in the union of the individual boundaries. Consequently, for  some $j_N\in F_N$ we have \[
 h^{j_N}[C_N]\cap\partial_X \overline U_{s_N(j_N)}\ne\varnothing.
\]
Put  $A_N=h^{j_N}[C_N]$. 

Since $h^{j_N}(p_N)\in V_{s_N(j_N)}$ and $\partial_X \overline U_{s_N(j_N)}\subset X\setminus U_{s_N(j_N)}$, the margin in~\eqref{eq:margin} gives 
\begin{equation}\label{eq:large}
 \diam A_N>\varepsilon.
\end{equation}
Moreover, by the definition of $H_N$,
\begin{equation}\label{eq:itinerary}
 h^{t-j_N}[A_N]=h^t[C_N]\subset \overline U_{s_N(t)}
\end{equation}
for all $t\in F_N$.

\subsection*{Step 3: Closed exclusions in the hyperspace} Fix $k\geq1$.  We will show that the continua $A_N$ are eventually contained in  a closed subset of the hyperspace which misses $\mathcal F_k$. To that end, define
\[
 \E_k=\bigcup_{\substack{r\in\Z\\|r|\leq \diam F_k}}
 \{C\in\C_\varepsilon(X):h^r[C]\subset \overline U_{b_k(r)}\}.
\]
Note that $\mathcal E_k$ is closed in the hyperspace, and by (5) we have
\begin{equation}\label{eq:excluded}
 \E_k\cap\F_k=\varnothing.
\end{equation}

For every $N\geq k$, Lemma~\ref{lem:label} applied at $j=j_N$ gives a time  $t\in F_N$ such that $|t-j_N|\leq \diam F_k$ and $s_N(t)= b_k(t-j_N)$. In view of~\eqref{eq:itinerary}, writing $r=t-j_N$ yields $h^r[A_N]\subset \overline U_{b_k(r)}.$
Hence \begin{equation}\label{eq:eventual}
 A_N\in\E_k\qquad(N\geq k).
\end{equation}

\subsection*{Step 4: The limit continuum} By~\eqref{eq:large} and compactness of $\C_\varepsilon(X)$,  a subsequence of $(A_N)$ converges in the Hausdorff metric to a continuum $A\in\C_\varepsilon(X)$. For any fixed $k$, equation~\eqref{eq:eventual} and closedness of $\E_k$ give $A\in\E_k$. By~\eqref{eq:excluded}, $A\notin\F_k$. Therefore,
\[
 A\notin\bigcup_{k=1}^{\infty}\F_k.
\]
Since the linked families $\mathcal F_k$ were arbitrarily chosen, this proves that $\C_\varepsilon(X)$ is not $\sigma$-linked. Lemma~\ref{lem:cover} now yields a Cantor family of pairwise disjoint subcontinua of diameter at least $\varepsilon$, as required.

\medskip

This concludes the proof of Theorem 1.


\end{document}